\documentclass[a4paper,11pt]{article}
\usepackage{amssymb,amsmath,amsthm,amsfonts}
\usepackage{bookmark}
\usepackage{graphicx}
\usepackage{authblk}
\usepackage{indentfirst}
\usepackage{url}
\usepackage{fancyhdr}
\usepackage[numbers]{natbib}
\usepackage{mathtools}
\usepackage[english]{babel}
\usepackage{caption}
\usepackage{hyperref}
\usepackage{booktabs,enumitem,xcolor}
\usepackage{tikz}
\usetikzlibrary{arrows.meta, positioning}

\definecolor{utInk}{HTML}{17354C}
\definecolor{utBlue}{HTML}{C00087}
\definecolor{utAccent}{HTML}{A34316}
\definecolor{utInternal}{HTML}{1659D4}
\tikzset{
  ut diagram/.style={x=1pt,y=1pt,line cap=round,line join=round,
    draw=utInk,line width=1.12pt,every node/.style={font=\normalsize,text=black,inner sep=1.5pt}},
  ut over/.style={preaction={draw=white,line width=4.6pt,line cap=butt}},
  ut flow/.style={-{Stealth[length=4.6pt,width=4.2pt]},line width=1pt},
  ut guide/.style={line width=.55pt,draw=black!70}
}

\newtheorem{theorem}{Theorem}[section]
\newtheorem{corollary}[theorem]{Corollary}

\newtheorem{lemma}[theorem]{Lemma}
\newtheorem{proposition}[theorem]{Proposition}

\theoremstyle{definition}

\newtheorem{remark}[theorem]{Remark}

\newcommand{\Q}{\mathbb Q}
\newcommand{\Z}{\mathbb Z}
\newcommand{\Om}{\Omega}
\newcommand{\rad}{\operatorname{rad}}
\newcommand{\Hil}{\operatorname{Hilb}}
\newcommand{\Radii}{\mathcal R}
\newcommand{\rank}{\operatorname{rank}}
\newcommand{\Tor}{\operatorname{Tor}}
\newcommand{\kk}{\mathbf{k}}
\newcommand{\RR}{\mathbb R}
\newcommand{\Dclass}{\mathcal D}
\newcommand{\Efield}{\mathcal E}
\newcommand{\Krad}{K}
\newcommand{\cat}{\operatorname{cat}}
\newcommand{\wt}[1]{\lvert #1\rvert_t}

\bookmarksetup{depth=2}
\title{Computability and non-realizability of radii of convergence of loop space Poincar\'e series}
\hypersetup{pdftitle={Computability and non-realizability of radii of Poincaré series of loop spaces},
  pdfauthor={Jian Liu, Kefeng Liu and Xiugui Liu}}

\author[1]{Jian Liu}
\author[1]{Kefeng Liu}%
\author[2]{Xiugui Liu}
\affil[1]{Mathematical Science Research Center, Chongqing University of Technology, Chongqing 400054, China}
\affil[2]{School of Mathematical Sciences, Nankai University, Tianjin 300071, China}

\makeatletter
    \renewcommand*{\@fnsymbol}[1]{\ensuremath{\ifcase#1\or \dagger\or *\or *\or
   \mathsection\or \else\@ctrerr\fi}}
\makeatother
\date{}

\begin{document}
\maketitle

\paragraph{Abstract}
For a finite simply connected CW complex $X$, let $\rho_X$ be the radius of convergence of the rational Poincar\'e series of its based loop space $\Om X$. We construct computable Liouville numbers $\lambda_2,\lambda_3,\ldots$ algebraically independent over the field generated by all finite $\rho_X$. In particular, $\lambda_2$ answers Problem~17 of F\'elix, Halperin and Thomas. For $\dim X=n$, $0<\rho_X<1$ and $s\ge1$, let $B_s$ be the sum of the $n-1$ loop space Betti numbers starting in degree $s$. We prove $B_s^{-1/s}=\rho_X+O_X(\log(s+1)/s)$. The block length $n-1$ is optimal, and the error bound is sharp for this estimator. From a fixed finite rational model of such an $X$ we compute $\rho_X$ to error $2^{-m}$ in $2^{O_X((m+1)2^m)}$ bit operations. For prescribed rational Betti numbers of $X$, the minimum radius is attained precisely by rational wedges of spheres.

\paragraph{Keywords}
{\small Rational homotopy theory, based loop space, Poincar\'e series, computable real number, algebraic independence, Liouville number.\par}

\footnotetext[1]
{ {\bf 2020 Mathematics Subject Classification.} Primary 55P62. Secondary 55P35, 11J81.}

\tableofcontents

\section{Introduction}\label{sec:intro}
Let $X$ be a finite simply connected CW complex and $\Om X$ its based loop space. Following F\'elix and Thomas \cite{FT}, write
\[
 b_j=\dim_\Q H_j(\Om X;\Q),\quad P_X(z)=\sum_{j\ge0}b_jz^j,\quad \rho_X=\rad P_X.
\]
Here $\rad$ denotes the radius of convergence and $\Radii$ the set of all such radii. Liu, Xie and Liu \cite{LXL} constructed two families of algebraic numbers in $\Radii$. F\'elix, Halperin and Thomas \cite[p.~520, Problem~17]{FHT1} asked for an explicit number in $(0,1)$ outside $\Radii$.

Every finite CW complex has the homotopy type of a finite simplicial complex, so $\Radii$ is countable. For a fixed $X$, the homotopy rank estimates of F\'elix, Halperin and Thomas \cite[Theorems~1.1 and~1.6]{FHT13} give approximations to $\rho_X$ \cite[p.~344]{FHT2}. We use consecutive Betti numbers of $\Om X$ to bound the time needed to compute $\rho_X$.

\subsection{Main results}
A real number $x$ is computable if an algorithm returns a dyadic rational within $2^{-m}$ of $x$ for each integer $m\ge1$. An irrational $x$ is a Liouville number if for every integer $N\ge1$ there exist integers $p,q$ with $q\ge2$ and $|x-p/q|<q^{-N}$.

Let $\Krad=\Q(\rho_X:\rho_X<\infty)$ be the field generated by the finite radii. Set $E_1(t)=2^t$ and $E_{r+1}(t)=2^{E_r(t)}$ for $r\ge1$. For $r\ge2$ and $j\ge1$, \eqref{eq:digits} chooses $c_{r,j}\in\{1,2\}$ by running a binary Turing machine for at most $E_r(m_j^2)$ steps, where $m_j=(j+2)!+4$. Set
\begin{equation}\label{eq:lambda}
 \lambda_r=\frac14+\sum_{j\ge1}c_{r,j}\,2^{-(j+2)!}.
\end{equation}

\begin{theorem}\label{thm:excluded}
The numbers $\lambda_2,\lambda_3,\ldots$ are computable Liouville numbers in $(1/4,1/3)$ and are algebraically independent over $\Krad$. Every nonempty open subinterval of $(0,1)$ contains a computable Liouville number outside $\Radii$.
\end{theorem}

In particular, $\lambda_2$ and $\lambda_3$ give distinct solutions to Problem~17. For every $r\ge2$ we have $c_{r,1}=c_{r,2}=c_{r,3}=1$, so
\[
 0<\lambda_r-\left(\frac14+2^{-6}+2^{-24}+2^{-120}\right)<4\cdot2^{-720}.
\]

For $n=\dim X$ and integers $s\ge1$, write
\[
 h_i=\dim_\Q H^i(X;\Q),\quad H=\sum_{i=2}^n h_i,\quad
 f(z)=\sum_{i=2}^n h_i z^{i-1},\quad B_s=\sum_{j=s}^{s+n-2}b_j.
\]
If $H=0$, then $P_X=1$ and $\rho_X=\infty$. We use natural logarithms. Subscripts on $O$ indicate dependence of the implied constant. In time bounds $O_X$ allows dependence on the fixed model of $X$.

\begin{theorem}\label{thm:growth}
Write $\rho=\rho_X$. If $0<\rho<1$, there are $c_X,C_X>0$ and $d_X\ge0$ such that
\begin{align}
 c_X\rho^{-s}&\le B_s\le C_X(s+1)^{d_X}\rho^{-s},\quad s\ge1,\label{eq:growth}\\
 B_s^{-1/s}&=\rho+O_X\!\left(\frac{\log(s+1)}s\right).\label{eq:rate}
\end{align}
For $0<\rho\le1$, we have $P_X(\rho)=\infty$ and
\[
 \liminf_{t\uparrow\rho}(1-t/\rho)P_X(t)\ge\frac1{\rho f'(\rho)}.
\]
\end{theorem}

For the wedge $X=\bigvee^q S^n$ of $q\ge2$ copies of $S^n$, the suspension formula gives $P_X(z)=(1-qz^{n-1})^{-1}$. For $n\ge3$ there are runs of $n-2$ zeros, so the block length in \eqref{eq:growth} is optimal. The error in \eqref{eq:rate} is sharp for $B_s^{-1/s}$. Indeed, for $X=(S^2\vee S^2)\times(S^2\vee S^2)$ the K\"unneth formula gives $P_X(z)=(1-2z)^{-2}$. Here $n=4$, $\rho_X=1/2$ and $b_j=(j+1)2^j$. Hence
\[
 B_s=(7s+17)2^s,\quad
 \rho_X-B_s^{-1/s}=\frac12\big(1-e^{-\log(7s+17)/s}\big)\sim\frac{\log s}{2s}.
\]

\begin{theorem}\label{thm:time}
Let $A$ be a finite-dimensional rational commutative differential graded algebra (CDGA) model of $X$ in nonnegative degrees with $A^0=\Q$ and $A^1=0$. Given the multiplication and differential tables of $A$, a single algorithm detects $\rho_X=\infty$ and otherwise computes, for each unary input $m\ge1$, an integer $0\le u\le2^m$ with $|u2^{-m}-\rho_X|\le2^{-m}$. For a fixed model with $0<\rho_X<1$, the algorithm takes $2^{O_X((m+1)2^m)}$ bit operations.
\end{theorem}

Thus for each such $X$ a deterministic Turing machine computes $\rho_X$ in time $E_2(K_Xm)$ for some $K_X$ and all sufficiently large $m$.

Write $\simeq_\Q$ for rational homotopy equivalence and take the empty wedge to be a point.

\begin{theorem}\label{thm:min}
Suppose $H>0$ and let $\eta$ be the unique positive solution of $f(\eta)=1$. We have $\eta\le\rho_X\le1$ and
\[
 \rho_X=\eta\quad\Longleftrightarrow\quad X\simeq_\Q\bigvee_{i=2}^n\bigvee^{h_i}S^i.
\]
If $\rho_X>\eta$, then $f(\rho_X)\ge1+1/(2(2H)^{n-1})$.
\end{theorem}

\subsection{Outline of the proof}
Assume $0<\rho=\rho_X\le1$. For $m\ge1$ let $Q_m(z)$ be the sum of the terms of degree at least $m$ in $f(z)\sum_{j=0}^{m-1}b_jz^j$. Cutting a semifree resolution of $\Q$ over a model of $X$ at generator degree $m$ gives $Q_m(\rho)\ge1$. For $0\le t<\rho$ we have
\[
 (1-t/\rho)\sum_{m\ge1}Q_m(\rho)(t/\rho)^{m-1}
   =P_X(t)\bigl(f(\rho)-f(t)\bigr).
\]
The left side is at least one. If $f(\rho)=1$, comparison with \eqref{eq:majorant} gives $P_X=(1-f)^{-1}$. By \eqref{eq:defect}, projection to word length one in the minimal Sullivan model is then injective on positive cohomology. This gives Theorem~\ref{thm:min}.

Put $v_i=\rank\pi_i(X)=\dim_\Q(\pi_i(X)\otimes_\Z\Q)$ for $i\ge2$. Killing the generators of degrees $\le r$ in the minimal model leaves those in degrees $r+1,\ldots,2r$ closed. Counting their products gives a uniform bound on $\sum_{r<i\le2r}v_i\rho^i$. For $\rho<1$, the Poincar\'e--Birkhoff--Witt formula then gives
\[
 \log\left(\sum_{j=0}^N b_j\rho^j\right)=\sum_{j=1}^N v_{j+1}\rho^j+O_X(1).
\]
Together with $Q_{s+n-1}(\rho)\ge1$, this proves \eqref{eq:growth}.

The bar construction computes $B_s$ in time $\exp(O_X(s))$. For $\rho<1$, taking $s$ of order $(m+1)2^m$ gives the time bound in Theorem~\ref{thm:time}.

For $r\ge2$ let $\Dclass_r$ consist of the real numbers computable to error $2^{-m}$ in deterministic time $E_r(Cm)$ for some $C>0$ and all sufficiently large $m$. The input is $m$ in unary and the output a signed dyadic with $m$ fractional bits and arbitrary integer part. We show that
\[
 \Krad\subseteq\Dclass_2,\qquad \lambda_r\in\Dclass_{r+1}\setminus\Dclass_r,\quad r\ge2.
\]
Let $y_j$ be the machine's dyadic output at precision $m_j$, or zero if no valid output is obtained in time. We choose $c_{r,j}$ so that $|\lambda_r-y_j|>2^{-m_j}$. Each machine occurs infinitely often and $m_j^2>Cm_j$ eventually. Conversely, simulating the tests with $(j+2)!\le m+4$ gives the required precision in time $E_{r+1}(C'm)$ for all large $m$. By Lemma~\ref{lem:field}, $\Dclass_r$ is a field containing every real number algebraic over it. Thus $\lambda_r$ is transcendental over $\Dclass_r$, which contains $\Krad$ and all $\lambda_i$ with $2\le i<r$.

In Section~\ref{sec:growth}, we study the growth of the Betti numbers of the based loop space and prove Theorems~\ref{thm:min} and~\ref{thm:growth}.
Section~\ref{sec:time} gives an algorithm for computing the radius of convergence and proves Theorem~\ref{thm:time}.
In Section~\ref{sec:diagonal}, we prove Theorem~\ref{thm:excluded} and construct a Cantor set of non-realizable Liouville numbers.

\section{Growth of the loop space Betti numbers}\label{sec:growth}
Let $A$ be an augmented associative differential graded algebra over a field $\kk$, concentrated in nonnegative degrees. For a graded vector space $J$ write $J^{[a,b]}=\bigoplus_{a\le i\le b}J^i$ and use the same convention for half-lines. Write $|x|$ for the degree of a homogeneous element $x$. Suppose $H^0(A)=\kk$, $H^1(A)=0$ and $\dim_\kk H^*(A)<\infty$. Take $n\ge2$ with $H^{>n}(A)=0$ and write
\[
 h_i=\dim_\kk H^i(A),\quad b_j=\dim_\kk\Tor_A^j(\kk,\kk),\quad
 P(z)=\sum_{j\ge0}b_jz^j,\quad \rho=\rad P.
\]
Both copies of $\kk$ carry the augmentation action, and $j$ in $\Tor_A^j$ is the total cohomological degree. Define $H,f,B_s$ as in Section~\ref{sec:intro} and assume $H>0$. For cochains on a simply connected space of finite type, the Eilenberg--Moore theorem \cite{EM,FHT1} identifies the $b_j$ with the Betti numbers of the based loop space over $\kk$.

\subsection{Semifree resolutions}
Write $\Hil J=\sum_j(\dim_\kk J^j)z^j$ for the Hilbert series, $[z^l]P$ for the coefficient of $z^l$ in $P$ and $\preceq$ for coefficientwise inequality. With these $h_i,b_j$ the polynomial of Section~\ref{sec:intro} is
\[
 Q_m(z)=\sum_{i=2}^n h_i\sum_{j=\max(0,m+1-i)}^{m-1}b_jz^{j+i-1},\qquad m\ge1.
\]

\begin{proposition}\label{prop:cut}
We have $0<\rho\le1$ and
\begin{equation}\label{eq:cut}
 \sum_{j\ge m}b_jz^j\preceq P(z)Q_m(z),\quad Q_m(\rho)\ge1,\quad m\ge1.
\end{equation}
Consequently,
\begin{align}
 \sum_{j=s}^{s+n-2}b_j\rho^j&\ge\frac1{f(\rho)},& s&\ge1,\label{eq:window}\\
 f(t)+\frac1{P(t)}&\le f(\rho),& 0&\le t<\rho.\label{eq:sharp}
\end{align}
\end{proposition}
\begin{proof}
Construct a semifree left resolution $(F,D)$ of $\kk$ with $F=A\otimes_\kk U$ as a graded left $A$-module, starting with $U^0=\kk$. Write $F_{<j}=A\otimes_\kk U^{<j}$. For $j\ge1$, adjoin a basis of $U^j$ whose differentials represent a basis of $H^{j+1}(F_{<j})$. Each stage has finite-dimensional cohomology. The connecting map $H^0(A)\otimes U^j\to H^{j+1}(F_{<j})$ is an isomorphism. Since $H^1(A)=0$, this kills cohomology in degree $j+1$ and preserves it through degree $j$. Thus $F\to\kk$ is a quasi-isomorphism. By degree, $D(U^j)\subset A^{\ge2}\otimes U^{<j}$, so $\kk\otimes_A F$ has zero differential and $\dim U^j=b_j$. The same construction on the right gives $F'=U'\otimes A$ with $\dim (U')^j=b_j$.

Set $d=\max\{i:h_i>0\}$. If $U$ has top degree $p$, then $H^{>d+p-1}(F_{<p})=0$ by filtration. Hence $H^{d+p}(F)\cong H^d(A)\otimes U^p\ne0$, a contradiction. Infinitely many $b_j$ are positive integers, so $\rho\le1$.

Let $(G,d_G)$ be the quotient complex $F/F_{<m}$. Write $H(G)=\bigoplus_l H^l(G)$. For $l\ge m$ we have
\[
 \dim H^l(G)=\dim H^{l+1}(F_{<m})
 \le\sum_{0\le j<m}b_j h_{l+1-j}=[z^l]Q_m(z)
\]
by filtering $F_{<m}$ by generator degree. Also $G^{<m}=0$. Since $G$ is semifree, $F'\otimes_A G\to\kk\otimes_A G=U^{\ge m}$ is a quasi-isomorphism. Filter the source by generator degree in $F'$. The successive quotients are $(U')^p\otimes_\kk G$ with differential $(-1)^p(1\otimes d_G)$. Both filtrations are finite in each total degree. Thus
\[
 \sum_{j\ge m}b_jz^j\preceq P(z)\Hil H(G)\preceq P(z)Q_m(z).
\]

Since $Q_m(0)=0$, iteration gives $P\preceq(\sum_{j<m}b_jz^j)/(1-Q_m)$. For $m=1$ we obtain
\begin{equation}\label{eq:majorant}
 P(z)\preceq\frac1{1-f(z)},\quad \rho\ge\eta\ge1/H>0,
\end{equation}
where $f(\eta)=1$ and $f(1/H)\le1$. If $Q_m(\rho)<1$, the majorant for $m$ converges at some $t>\rho$. This proves \eqref{eq:cut}. Take $m=s+n-1$ to get
\[
 1\le Q_{s+n-1}(\rho)\le f(\rho)\sum_{j=s}^{s+n-2}b_j\rho^j.
\]
Finally, $h_i b_j\rho^{j+i-1}$ occurs in $Q_m(\rho)$ precisely for $j+1\le m\le j+i-1$. With $y=t/\rho$, summing the inequalities $Q_m(\rho)\ge1$ gives
\[
 1\le(1-y)\sum_{m\ge1}Q_m(\rho)y^{m-1}
 =\sum_{i\ge2,\,j\ge0}h_i b_j\rho^{j+i-1}y^j(1-y^{i-1})
 =P(t)\bigl(f(\rho)-f(t)\bigr).\qedhere
\]
\end{proof}

By \eqref{eq:sharp}, $P(\rho)=\infty$ and
\begin{equation}\label{eq:boundary}
 \liminf_{t\uparrow\rho}(1-t/\rho)P(t)\ge\frac1{\rho f'(\rho)}
 =\frac1{\sum_{i=2}^n(i-1)h_i\rho^{i-1}}.
\end{equation}
For the wedge of Theorem~\ref{thm:min}, the suspension formula gives $P=(1-f)^{-1}$. Thus equality holds in \eqref{eq:sharp} and \eqref{eq:boundary}. The divergence on the real axis gives condition~(1.3) of \cite[p.~2522]{FHT17} and the divergence hypothesis of \cite[p.~1374, Theorem~4.1]{HT} for a finite simply connected rationally hyperbolic base ($Z$ in the latter theorem). The remaining hypotheses, including inertness in the latter theorem, are unchanged.

\subsection{The smallest radius}
If $\rho=\eta$, then \eqref{eq:sharp} gives $P(t)\ge(1-f(t))^{-1}$ for $0\le t<\eta$. Comparing with \eqref{eq:majorant}, we have
\[
 \rho=\eta\quad\Longleftrightarrow\quad P(z)=(1-f(z))^{-1}.
\]

\begin{proof}[Proof of Theorem~\ref{thm:min}]
Let $M=(\Lambda V,d)$ be the minimal Sullivan model of $X$, with $V^i$ dual to $\pi_i(X)\otimes\Q$. In the free graded-commutative algebra $\Lambda V$, $(\Lambda V)^i$ denotes degree $i$ and $\Lambda^a V$ word length $a$. Put $\Lambda^{\ge a}V=\bigoplus_{b\ge a}\Lambda^b V$. Since boundaries are decomposable, projection to word length one induces $\ell_i:H^i(M)\to V^i$ for $i\ge2$. Put $d_i=\dim\ker\ell_i$ and $\Delta(z)=\sum_{i=2}^n d_i z^{i-1}$. We claim that
\begin{equation}\label{eq:defect}
 \Delta(z)\preceq 1-P_X(z)(1-f(z)).
\end{equation}

Write $M^+=M^{>0}$ and $\Lambda^+ W=\Lambda^{\ge1}W$ for the augmentation ideals. Take the acyclic closure $F=M\otimes\Lambda\bar V$ with differential $D$ extending $d$, where $\bar V$ is a copy of $V$ with $|\bar v|=|v|-1$. By \cite[Proposition~3.12]{FHT2} and \cite[\S16]{FHsurvey}, we have $D\bar v-v\in V\cdot\Lambda^+(V\oplus\bar V)$. Thus $D$ increases the number of unbarred letters by at least one. Put $I=M^+F$. The quotient $F/I$ has zero differential and Hilbert series $P_X$. The exact sequence of $I\subset F$ gives $\Hil H(I)=z(P_X-1)$.

Let $x\in M^+$ be a homogeneous cocycle with zero linear part. Write $x=Dy$ in $F$ with $|y|>0$. If $y$ has a pure barred term, let $g$ be its pure barred component of least length $a$. Let $D_0$ and $\sigma$ be the derivations of degrees $1$ and $-1$ given by $D_0\bar v=v$, $D_0v=0$, $\sigma v=\bar v$ and $\sigma\bar v=0$. The length-$a$ part of $Dy$ with exactly one unbarred letter is $D_0g$. Since $g$ is purely barred, $\sigma D_0g=ag\ne0$. This contradicts the choice of $x$. Hence $y\in I$.

Filter $I$ by degree in $\Lambda\bar V$. The first page of the resulting spectral sequence has Hilbert series $zfP_X$. Its column of barred degree zero is $H^{>0}(M)$ and the limiting column is the image of $H(M^+)\to H(I)$. By the preceding paragraph this map kills $\ker\ell_i$ in degree $i$. Thus $z(P_X-1)\preceq zfP_X-z\Delta$, proving \eqref{eq:defect}.

For $0<t<\eta$, apply \eqref{eq:sharp}, \eqref{eq:defect} and \eqref{eq:majorant} to obtain
\begin{equation}\label{eq:gap}
 f(\rho_X)\ge1+\frac{\Delta(t)}{P_X(t)}\ge1+\Delta(t)(1-f(t)).
\end{equation}
If some $d_i>0$, take $t=1/(2H)$. Then $f(t)\le1/2$ and $\Delta(t)\ge t^{n-1}$, giving the stated gap.

If all $\ell_i$ are injective, extend graded left inverses $V^i\to H^i(M)$ to an algebra map $M\to\Q\oplus H^{>0}(M)$ with zero differential and zero products in positive degrees on the right. Decomposability of $dV$ makes this a chain map. It induces the identity in cohomology by the choice of left inverses. The target also models the wedge. Indeed, take a piecewise polynomial top form of integral one on each triangulated sphere and extend it by zero on the others. These forms have zero products and represent a basis in positive degrees. Sullivan's classification \cite{FHT1} gives the rational equivalence. Conversely the suspension formula for the wedge gives $\rho_X=\eta$.
\end{proof}

\begin{corollary}\label{cor:manifold}
Let $X$ be a simply connected closed $n$-manifold with $H^i(X;\Q)\ne0$ for some $0<i<n$. For $0<t<\eta$, we have
\[
 \rho_X-\eta\ge\frac{t^{n-1}(1-f(t))}{f'(1)}.
\]
\end{corollary}
\begin{proof}
By Poincar\'e duality the top class is a product of positive classes, so $d_n=1$. Apply \eqref{eq:gap} and $f(\rho_X)-f(\eta)\le f'(1)(\rho_X-\eta)$.
\end{proof}

\subsection{Homotopy ranks on dyadic intervals}
Return to $X$ with $H>0$. Write $\rho=\rho_X$ and $v_i=\dim V^i=\rank\pi_i(X)$. By the Milnor--Moore and Poincar\'e--Birkhoff--Witt theorems,
\begin{equation}\label{eq:pbw}
 P_X(z)=\prod_{\substack{j\ge1\\j\ \mathrm{even}}}(1-z^j)^{-v_{j+1}}
        \prod_{\substack{j\ge1\\j\ \mathrm{odd}}}(1+z^j)^{v_{j+1}}.
\end{equation}
In particular $v_{j+1}\le b_j$. For $0<t<1$ the logarithm of each partial product is at most $(1-t)^{-1}\sum_{j\ge1}v_{j+1}t^j$. Thus for $\rho<1$ the series $\sum_i v_i z^i$ has radius $\rho$, $X$ is rationally hyperbolic and
\begin{equation}\label{eq:alpha}
 \alpha_X=\limsup_{i\to\infty}\frac{\log v_i}{i}=-\log\rho,\quad \log0=-\infty.
\end{equation}

Put $k=\lfloor n/2\rfloor+1$, $\delta=1/(k-1)$, $C_k=2^k k!\,(k-1)$ and $L=HC_k$.

\begin{proposition}\label{prop:weighted}
For $0<\rho\le1$ and every integer $r\ge1$, we have
\begin{equation}\label{eq:dyadic}
 \sum_{i=r+1}^{2r}v_i\rho^{i-\delta}\le C_k,\qquad
 \sum_{j=r}^{2r-1}v_{j+1}\rho^j\le L.
\end{equation}
\end{proposition}
\begin{proof}
Write $\cat_0$ for rational Lusternik--Schnirelmann category, normalized by $\cat_0 S^i=1$ for $i\ge2$. As in \cite[p.~92, (3.3)]{FHT13}, divide $M$ by the ideal $(V^{\le r})$ generated by $V^{\le r}$. The projection is surjective on indecomposables, so the mapping theorem \cite[Theorem~29.5]{FHT1} gives $\cat_0(M/(V^{\le r}))\le\cat_0 X\le\lfloor n/2\rfloor$. Hence every product of $k$ positive cohomology classes in the quotient vanishes.

Write $\bar d$ for the quotient differential and set $E=V^{[r+1,2r]}$. We have $\bar d E=0$ since decomposables have degree at least $2r+2$. Let $\theta_\ell$ be the composite of $\bar d$ on $V^{>2r}$ with projection onto $\Lambda^\ell E$. Each word of length $k$ in $E$ is a boundary. In a primitive only the monomials with exactly one letter of degree $>2r$ contribute to the projection of its differential onto $\Lambda^k E$. Since $\theta_\ell$ raises degree by one, we obtain
\begin{equation}\label{eq:words}
 \Lambda^k E\subseteq\sum_{\ell=2}^k
 \theta_\ell\big(V^{[\ell(r+1)-1,\,2\ell r-1]}\big)\Lambda^{k-\ell}E.
\end{equation}
The interval on the right lies in $(\ell r,2\ell r]$.

Fix $0<t<\rho$. Give a word of degree $i$ and length $a$ weight $t^{i-a\delta}$. Write $\wt{J}$ for the sum of the weights of a homogeneous basis of a subspace $J$ of fixed length. Set
\[
 S_r(t)=\sum_{r<i\le2r}v_i t^{i-\delta},\quad M_t=\sup_{r\ge1}S_r(t).
\]
Since $v_{j+1}\le b_j$, we have $S_r(t)\to0$ as $r\to\infty$. Suppose $M_t\ge2k$ and take $r$ with $S_r(t)=M_t$.

Choose $k$ distinct elements of a homogeneous basis of $E$ in order. Each has weight at most one, so the weight available at each step is at least $M_t/2$. The products for distinct unordered choices are linearly independent, also for odd generators. The map $\theta_\ell$ multiplies weights by $t^{1-(\ell-1)\delta}\le1$. Dividing by $k!$ and applying \eqref{eq:words} gives
\[
 \frac{(M_t/2)^k}{k!}\le\wt{\Lambda^k E}
 \le\sum_{\ell=2}^k t^{1-(\ell-1)\delta}S_{\ell r}(t)M_t^{k-\ell}
 \le(k-1)M_t^{k-1}.
\]
Thus $M_t\le C_k$, also valid for $M_t<2k$. Let $t\uparrow\rho$ for each fixed $r$ and use $\rho^{\delta-1}\le1/\rho\le H$.
\end{proof}

\subsection{Partial sums at the radius}
Suppose $0<\rho<1$. For nonnegative functions write $a\ll_X b$ or $b\gg_X a$ if $a=O_X(b)$, and $a\asymp b$ if each is bounded by a constant multiple of the other. For an integer $D\ge1$ denote by $P_D$ the product in \eqref{eq:pbw} over $1\le j\le D$. It agrees with $P_X$ through degree $D$. Put
\[
 u_j=v_{j+1}\rho^j,\quad U_N=\sum_{j=1}^N u_j,\quad T_N=\sum_{j=0}^N b_j\rho^j.
\]

\begin{theorem}\label{thm:sums}
For $N\ge1$, we have
\[
 \log T_N=U_N+O_X(1)=\log P_X(\rho e^{-1/N})+O_X(1).
\]
In particular, $T_{2N}\le C_X T_N$ for some $C_X>0$, and $\log N-O_X(1)\le U_N\le L(1+\log_2 N)$.
\end{theorem}
\begin{proof}
For $0\le x\le\rho$, both $-\log(1-x)$ and $\log(1+x)$ equal $x+O_\rho(x^2)$. Since $\sum_{j\ge1}u_j\rho^j<\infty$, we have $\log P_D(\rho)=U_D+O_X(1)$. Also $T_N\le P_N(\rho)$.

The coefficients of $P_D(\rho z)/P_D(\rho)$ give a probability distribution on degrees. By \eqref{eq:dyadic} on the intervals $[2^l,2^{l+1})$, its mean satisfies
\[
 \frac{\rho P_D'(\rho)}{P_D(\rho)}
 \le\frac1{1-\rho}\sum_{j\le D}j u_j\le\frac{4LD}{1-\rho}.
\]
Take $D=\lfloor(1-\rho)N/(8L)\rfloor$ for $N$ sufficiently large. By Markov's inequality at least half the mass lies in degrees $\le N$. Thus $T_N\ge P_D(\rho)/2$ since $P_D\preceq P_X$. A bounded number of dyadic intervals covers $(D,N]$, so $U_N-U_D=O_X(1)$.

Expanding the logarithm at $\rho e^{-1/N}$ gives $\sum_{j\ge1}u_j e^{-j/N}+O_X(1)$. By \eqref{eq:dyadic},
\[
 \sum_{j\le N}u_j(1-e^{-j/N})\le\frac1N\sum_{j\le N}j u_j\le4L,\qquad
 \sum_{j>N}u_j e^{-j/N}\le L\sum_{l\ge0}e^{-2^l}.
\]
Finally, \eqref{eq:dyadic} gives $U_{2N}-U_N\le L$ and $U_N\le L(1+\log_2 N)$. Summing \eqref{eq:window} over disjoint blocks gives $T_N\gg_X N$.
\end{proof}

For instance, for every real $\beta$ we have
\[
 T_N\asymp N^\beta
 \quad\Longleftrightarrow\quad U_N=\beta\log N+O_X(1)
 \quad\Longleftrightarrow\quad P_X(\rho y)\asymp(1-y)^{-\beta}\quad(y\uparrow1).
\]
For the last equivalence use $1-e^{-1/N}\sim1/N$ and monotonicity on $[e^{-1/N},e^{-1/(N+1)}]$.

\begin{proof}[Proof of Theorem~\ref{thm:growth}]
By \eqref{eq:window} and Theorem~\ref{thm:sums},
\[
 \frac1{f(\rho)}\le\rho^s B_s\le\rho^{-(n-2)}T_{s+n-2}
 \ll_X(s+1)^{L/\log 2}.
\]
This gives \eqref{eq:growth}. Taking logarithms and dividing by $-s$ gives $\log(B_s^{-1/s})=\log\rho+O_X(\log(s+1)/s)$, proving \eqref{eq:rate}. The last assertion is \eqref{eq:boundary}.
\end{proof}

For the $a$-fold product $X=(\bigvee^q S^2)^a$ with $q,a\ge2$, we have $b_j=\binom{j+a-1}{a-1}q^j$. Thus for any fixed $p\ge1$,
\[
 \left(\sum_{j=s}^{s+p-1} b_j\right)^{-1/s}
 =q^{-1}\left(1-(a-1)\frac{\log s}{s}+O_{a,q,p}(1/s)\right).
\]

\section{Computing the radius}\label{sec:time}
Let $A$ be a finite-dimensional rational CDGA in nonnegative degrees with $A^0=\Q$ and $A^1=0$, given by tables in a homogeneous basis. Use the notation of Section~\ref{sec:growth} over $\Q$, so $P$ is the Tor series and $\rho=\rad P$. For a model of $X$ we have $P=P_X$.

\begin{lemma}\label{lem:bar}
Every finite simply connected CW complex admits such a model. For $D\ge1$, the numbers $b_0,\ldots,b_D$ can be computed in $\exp(O_A(D))$ bit operations.
\end{lemma}
\begin{proof}
Let $M$ be the minimal Sullivan model of $X$ and $n=\dim X$. Take a complement $C$ of the cocycles in $M^n$. The ideal $C\oplus M^{>n}$ is acyclic since $dC$ is the space of boundaries in degree $n+1$ and $H^{>n}(M)=0$. Write $M_{\le n}=M/(C\oplus M^{>n})$. This quotient is finite dimensional since $M$ has finite type.

The reduced bar construction computes $\Tor_A(\Q,\Q)$. Each desuspended letter has degree at least one, so through degree $D+1$ we need only words of length $\le D+1$. There are $\exp(O_A(D))$ such words. Each column of the differential uses $O(D)$ entries of the fixed tables. Clearing a common denominator gives integer entries of $O_A(\log(D+2))$ bits.

For a matrix with at most $N$ rows and columns and entries of at most $l$ bits, the determinant bound gives $O(N(l+\log(N+1)))$ bits for every minor. Fraction-free elimination computes the rank in time polynomial in $N$ and $l$. Take $N=\exp(O_A(D))$ and subtract the ranks of the two adjacent differentials from the dimension in each degree $j\le D$.
\end{proof}

\subsection{Intervals containing the radius}
Compute $h_i$ by rational linear algebra. If $H=0$, the augmentation is a quasi-isomorphism and $P=1$. Otherwise take $n=\max\{i:h_i>0\}$ or any upper bound for this degree. Put $k=\lfloor n/2\rfloor+1$ and $L=HC_k$ as in Proposition~\ref{prop:weighted}.

Let $M=(\Lambda V,d)$ be the minimal Sullivan model of $A$ and put $v_i=\dim V^i$. The acyclic closure used in the proof of Theorem~\ref{thm:min} gives $\Tor_A(\Q,\Q)\cong\Lambda\bar V$ as graded vector spaces, hence \eqref{eq:pbw} for $P$. Let $p:M\to M_{\le n}$ be the quotient map of Lemma~\ref{lem:bar}. Since $V=V^{\ge2}$ and $2k>n$, the quasi-isomorphism $p$ factors as
\[
 M\xrightarrow{\ \pi\ }M/\Lambda^{\ge k}V\xrightarrow{\ g\ }M_{\le n}.
\]
In the homotopy category $p^{-1}g$ is a left inverse to $\pi$. By the Sullivan model characterization of rational category \cite{FHT1}, $\cat_0 M\le k-1$. The mapping theorem \cite[Theorem~29.5]{FHT1} gives the same bound for $M/(V^{\le r})$. Thus every product of $k$ positive cohomology classes in this quotient vanishes, and the proof of Proposition~\ref{prop:weighted} gives \eqref{eq:dyadic}.

\begin{proposition}\label{prop:cert}
For $s\ge1$ put
\[
 D=s+n-2,\quad J=1+\lfloor\log_2 D\rfloor,\quad
 W_D=3(n-1)H^{n-2}(D+1)^{2LJ}.
\]
Then $B_s>0$ and
\begin{equation}\label{eq:cert}
 (H B_s)^{-1/s}\le\rho\le\min\{1,(W_D/B_s)^{1/s}\}.
\end{equation}
The interval has length at most $\log(HW_D)/s$. Given a rational $q$ with $\rho\le q<1$, one may replace $W_D$ in both bounds by
\begin{equation}\label{eq:fastW}
 W'_D=3(n-1)H^{n-2}\,2^{\lceil 2LJ/(1-q)\rceil}.
\end{equation}
\end{proposition}
\begin{proof}
By \eqref{eq:window}, $H\rho^s B_s\ge1$. Set $y=D/(D+1)$. For $0\le x\le y$ we have
\[
 \log(1+x)\le-\log(1-x)\le x\frac{-\log(1-y)}y\le 2x\log(D+1).
\]
Take $x=(\rho y)^j$ in the product $P_D$ obtained by restricting \eqref{eq:pbw} to $j\le D$. The $J$ intervals $[2^l,2^{l+1})$, $0\le l<J$, cover $1\le j\le D$. By \eqref{eq:dyadic}, $\log P_D(\rho y)\le2LJ\log(D+1)$. For $s\le j\le D$ we have
\[
 b_j\rho^j\le y^{-j}P_D(\rho y)\le3P_D(\rho y),\quad
 \rho^{s-j}\le H^{n-2}.
\]
Summing gives $\rho^s B_s\le W_D$. For $\rho\le q<1$, use $-\log(1-x)\le x/(1-q)$ for $x\le q$ and $e^u\le2^{2u}$ for $u\ge0$ to obtain $\rho^s B_s\le W'_D$.

Write $W$ for either bound. The upper endpoint is at most one and the ratio of the endpoints is at most $(HW)^{1/s}$. Thus the length is at most $1-(HW)^{-1/s}\le\log(HW)/s$.
\end{proof}

\begin{proof}[Proof of Theorem~\ref{thm:time}]
Suppose $H>0$. For $s=1,2,4,\ldots$, compute $B_s$ by Lemma~\ref{lem:bar}. Start with $W=W_D$. At the first step with $x=W_D/B_s<1$, put $q=1-(1-x)/s$. By concavity, $\rho\le x^{1/s}\le q<1$. Thereafter take $W=\min\{W_D,W'_D\}$ with this $q$ in \eqref{eq:fastW}.

Stop when $\lceil\log_2(HW)\rceil/s\le2^{-m-2}$. This is an integer comparison. Since $\log W_D=O_X(\log^2(s+1))$, the test succeeds by $s=O_X((m+1)^2 2^m)$, including for $\rho=1$. Compute the endpoints in \eqref{eq:cert} with $W$ in place of $W_D$ to error $2^{-m-3}$ by rational bisection. Round the midpoint of the two approximations to the nearest multiple of $2^{-m}$ in $[0,1]$. The half-length, endpoint error and rounding error sum to at most $2^{-m-3}+2^{-m-3}+2^{-m-1}<2^{-m}$. Each bisection step raises a dyadic rational to the $s$th power and clears denominators. Since $\log B_s=O_X(s)$ by \eqref{eq:majorant}, the integers have $O_X((m+1)s)$ bits.

For $\rho<1$, Proposition~\ref{prop:cert} gives
\[
 \rho\le(W_D/B_s)^{1/s}\le\rho(HW_D)^{1/s}\longrightarrow\rho.
\]
Thus $q$ is obtained at a step depending only on the model unless the algorithm stops earlier. Now $\log W'_D=O_X(\log(s+1))$, so $s=O_X((m+1)2^m)$ suffices. Lemma~\ref{lem:bar} gives the bound $2^{O_X((m+1)2^m)}$, including the comparisons and polynomial overhead for a single tape.
\end{proof}

\begin{remark}\label{rem:input}
For a finite simply connected simplicial complex $X$, construct its minimal model through degree $\dim X$ with a map to rational piecewise polynomial forms. In degree $i$ adjoin closed generators for the cokernel in cohomology and then generators killing a basis of the kernel in degree $i+1$. The latter create no new cochains in degree $i+1$ since there are no degree-one generators. Integration on simplices detects cohomology by the simplicial de Rham theorem \cite{FHT1}. Solve the face and differential equations over $\Q$ with increasing polynomial degree bounds. Each search terminates since the required representatives and primitives have finite polynomial degree. Truncate as in Lemma~\ref{lem:bar}. The time bound in Theorem~\ref{thm:time} starts with the resulting tables.
\end{remark}

\subsection{Bounds from the homotopy ranks}\label{sec:short}
Return to $n=\dim X$. For $\lambda_2$ and $\lambda_3$ in \eqref{eq:lambda} we need approximations to $\rho_X$ only for sufficiently large $m$. Combining \eqref{eq:window} with the individual rank bound of F\'elix, Halperin and Thomas \cite[p.~84, Theorem~1.1]{FHT13} gives the first estimate below. Their bound on the maximum rank gives the second.

\begin{proposition}\label{prop:alternate}
Suppose $0<\rho=\rho_X<1$ and put $\mu_s=\max_{s+2\le i\le s+n}v_i$. Then
\[
 B_s^{-1/s}=\rho+O_X(s^{-1/2}),\qquad
 \mu_s^{-1/s}=\rho+O_X(1/\log s).
\]
For all large $m$ these approximations give $\rho$ to error $2^{-m}$ in times $E_2(K_Xm)$ and $E_3(K'_Xm)$, respectively, for constants $K_X,K'_X>0$.
\end{proposition}
\begin{proof}
By \cite[p.~84, Theorem~1.1]{FHT13} and \eqref{eq:alpha},
\[
 v_i\rho^i\le\max\{1,(2n)^ne^{-\alpha_X}\}\le A_0=(2n)^n,\quad i\ge2.
\]
For $0<y<1$, \eqref{eq:pbw} gives
\[
 \log P_X(\rho y)\le\frac1{1-\rho}\sum_{j\ge1}v_{j+1}(\rho y)^j
 \le\frac{A_0}{\rho(1-\rho)}\frac{y}{1-y}.
\]
Take $y=e^{-1/\sqrt{s}}$. We have $y/(1-y)\le\sqrt{s}$, so by \eqref{eq:window},
\[
 \frac1{f(\rho)}\le\rho^s B_s\le
 \rho^{-(n-2)}y^{-(s+n-2)}P_X(\rho y)\le\exp\bigl(O_X(\sqrt{s})\bigr).
\]
Taking logarithms gives the first estimate.

Set $h=\max_i h_i$, including $h_0=1$. By \cite[p.~84, Theorem~1.1]{FHT13}, for all sufficiently large $s$,
\begin{equation}\label{eq:fht}
 -\frac{\beta(n,h)}{\log s}\le\frac{\log\mu_s}{s}-\alpha_X\le\frac{\gamma(n,h)}s,
\end{equation}
where
\[
 \beta(n,h)=40(2n\log(2n)+\log(h+1)+1)\log(nh),\quad
 \gamma(n,h)=n\log(h+1)+2n\log(2n).
\]
For $R_s=\sum_{i=s+2}^{s+n}v_i$ we have $\mu_s\le R_s\le(n-1)\mu_s$. Thus replacing $\mu_s$ by $R_s$ in the normalized logarithm costs at most $\log(n-1)/s$. Equations~\eqref{eq:alpha} and~\eqref{eq:fht} give the second estimate.

To compute $\mu_s$, first compute $P_X$ through degree $D=s+n$ by Lemma~\ref{lem:bar}. Divide out the factors of \eqref{eq:pbw} in increasing order of $j$. After removing the factors of degree $<j$, the coefficient of $z^j$ is $v_{j+1}$. Each remaining product and each single factor has coefficients bounded by those of $P_X$, hence of $O_X(D)$ bits through degree $D$ by convergence at any fixed $0<t<\rho$. Compute each factor modulo $z^{D+1}$ by binary powering with exponents at most $v_{j+1}$. Triangular division by a series with constant term one uses at most $D$ products for each coefficient. Thus all intermediate integers have $O_X(D)$ bits and the divisions take polynomial time in $D$.

For $B_s$ take $s=2^{4m}$, and for $\mu_s$ take $s=2^{2^{2m}}$. Both errors are $O_X(2^{-2m})$, hence at most $2^{-m-1}$ for all large $m$. In either case write $b$ for the computed integer. Return zero if $b=0$. Otherwise round $b^{-1/s}$ to the nearest multiple of $2^{-m}$ by comparing $bt^s$ with one at dyadic midpoints $t$. The total cost $\exp(O_X(s+n))$ is bounded by $E_2(K_Xm)$ and $E_3(K'_Xm)$, respectively.
\end{proof}

\section{Non-realizable radii and algebraic independence}\label{sec:diagonal}
Use a two-way infinite tape with alphabet $\{0,1\}$ and blank $0$. On input $m$, put ones in cells $0,\ldots,m-1$ and start at cell zero. For each $d=1,2,\ldots$, take states $1,\ldots,d$ with initial state $1$ and halting state $0$. Order the rows by (state, scanned bit) and the entries by (written bit, move, next state), both lexicographically with left before right and integers in increasing order. List the complete tables lexicographically for each $d$ and denote the resulting machines by $\mathsf T_1,\mathsf T_2,\ldots$. On halting, read cells $0,\ldots,m$ as a binary integer with the least significant bit first. The algorithms of Section~\ref{sec:time} use this convention with polynomial overhead.

\subsection{The choice of digits}
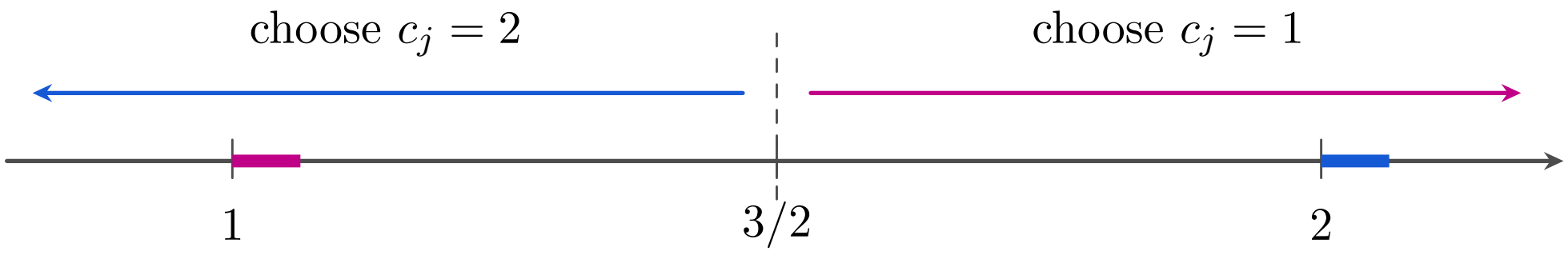
\begin{figure}[htbp]
\centering
\begin{tikzpicture}[ut diagram]
  \draw[ut guide,ut flow] (-181,0)--(185,0);
  \draw[dashed,ut guide] (0,-9)--(0,33);
  \draw[ut guide] (-128,-4)--(-128,5) (128,-4)--(128,5);
  \draw[ut guide] (0,-4)--(0,5);
  \draw[utBlue,line width=3pt,line cap=butt] (-128,0)--(-112,0);
  \draw[utInternal,line width=3pt,line cap=butt] (128,0)--(144,0);
  \node at (-128,-15) {$1$};
  \node at (0,-15) {$3/2$};
  \node at (128,-15) {$2$};
  \draw[utInternal,ut flow] (-8,16)--(-175,16);
  \draw[utBlue,ut flow] (8,16)--(175,16);
  \node at (-92,30) {choose $c_j=2$};
  \node at (92,30) {choose $c_j=1$};
\end{tikzpicture}
\caption{Subtract $S_{j-1}$ and divide by $w_j$. An output at or to the left of $3/2$ gives $c_j=2$, and one to the right gives $c_j=1$. The two segments of length $1/16$ contain the corresponding values of $(x-S_{j-1})/w_j$.}
\label{fig:separation}
\end{figure}

Fix $r\ge2$. Write $x=\lambda_r$ and $c_j=c_{r,j}$. Let $S_j$ denote the truncation of \eqref{eq:lambda} after $j$ terms of the sum, with $S_0=1/4$. For $j\ge1$ put
\[
 a_j=(j+2)!,\quad w_j=2^{-a_j},\quad m_j=a_j+4,\quad i_j=1+\nu_2(j),
\]
where $\nu_2(j)$ is the exponent of $2$ in $j$. Run $\mathsf T_{i_j}$ on input $m_j$ for at most $E_r(m_j^2)$ steps. If it halts within this time with output $u\le2^{m_j}$, put $y_j=u2^{-m_j}$. Otherwise put $y_j=0$. Take
\begin{equation}\label{eq:digits}
 c_j=\begin{cases}
  2,&y_j\le S_{j-1}+\tfrac32w_j,\\
  1,&y_j>S_{j-1}+\tfrac32w_j,
 \end{cases}
 \qquad S_j=S_{j-1}+c_jw_j.
\end{equation}
Thus we choose the truncation farther from $y_j$, taking the larger one in case of equality. Figure~\ref{fig:separation} shows the two possible intervals for $x$.

\begin{lemma}\label{lem:separation}
For $j\ge1$, we have
\[
 0<x-S_j<4w_{j+1}<\frac{w_j}{16},\qquad
 |x-y_j|>\frac{7w_j}{16}>2^{-m_j}.
\]
\end{lemma}
\begin{proof}
Since $a_{l+1}-a_l\ge18$, we have $0<x-S_j\le2\sum_{l>j}w_l<4w_{j+1}<w_j/16$. By \eqref{eq:digits}, $|S_j-y_j|\ge w_j/2$. Subtract the tail and use $2^{-m_j}=w_j/16$.
\end{proof}

For $j=1,2,3$ the indices $i_j$ are $1,2,1$. Both $\mathsf T_1$ and $\mathsf T_2$ erase the first one and move left. The former halts at once and the latter on the next blank, leaving the other input cells unchanged. Thus $y_j=1-2^{1-m_j}$ and $c_1=c_2=c_3=1$. Lemma~\ref{lem:separation} gives the bound in Section~\ref{sec:intro}.

\begin{proposition}\label{prop:exclude}
For every $r\ge2$, $\lambda_r$ is a computable Liouville number in $(1/4,1/3)\setminus\Radii$. The computable Liouville numbers outside $\Radii$ are dense in $(0,1)$.
\end{proposition}
\begin{proof}
Each simulation is finite, so Lemma~\ref{lem:separation} gives a computable $x\in(1/4,1/3)$. The denominator of $S_j$ divides $2^{a_j}$ and $0<x-S_j<4\cdot2^{-(j+3)a_j}$. For rational $x$ of denominator $v$ this difference is at least $1/(v2^{a_j})$, a contradiction for large $j$. For each $N\ge1$ it is less than $2^{-Na_j}$ for all large $j$. Thus $x$ is a Liouville number.

Fix a machine $\mathsf T_i$. For every odd $b\ge1$ we have $i_j=i$ at $j=2^{i-1}b$. Along this subsequence $m_j\to\infty$ and $E_r(m_j^2)\ge E_r(Cm_j)$ eventually for each fixed $C$. By Lemma~\ref{lem:separation}, no table running in time $E_r(Cm)$ can return an approximation to $x$ in $[0,1]$ with error $\le2^{-m}$ for all large $m$. If $x=\rho_X$, Theorem~\ref{thm:time} gives such a table.

For a prescribed interval take a dyadic $S_0$ in its interior and replace $a_j$ by $(j+2)!+h$. Choose $h\ge0$ so that $2^{a_1}S_0$ is integral and $S_0+4w_1$ lies in the interval. The differences $a_{j+1}-a_j$ are unchanged and $a_{j+1}/a_j\to\infty$. The same proof applies.
\end{proof}

The first estimate in Proposition~\ref{prop:alternate} gives $\lambda_2\notin\Radii$ without Proposition~\ref{prop:weighted}. The second gives $\lambda_3\notin\Radii$ independently of both Propositions~\ref{prop:cut} and~\ref{prop:weighted}.

\begin{remark}\label{rem:noclock}
For exclusion alone one can omit the time limit. Enumerate the finite rational tables of Section~\ref{sec:time}, checking the CDGA identities exactly. By Lemma~\ref{lem:bar} every $X$ has a model on this list. Write $\rho_j$ for the radius of the $j$th Tor series, replacing infinity by one. At step $j$ use Proposition~\ref{prop:cert} to compute $y_j$ with $|y_j-\rho_j|\le w_j/16$ and apply \eqref{eq:digits}. Lemma~\ref{lem:separation} gives $|x'-\rho_j|>3w_j/8$ for the resulting number $x'$.
\end{remark}

\subsection{Algebraic independence over the field of radii}\label{sec:independence}
\begin{lemma}\label{lem:field}
For $r\ge2$ the class $\Dclass_r$ defined in Section~\ref{sec:intro} is a field and contains every real number algebraic over it.
\end{lemma}
\begin{proof}
For fixed operands choose integer upper bounds on their absolute values and a positive rational lower bound on the absolute value of each nonzero divisor. With these bounds fixed, $m+O(1)$ bits suffice for the field operations and rounding. Increasing $C$ absorbs a polynomial increase in running time.

Let $\xi$ be real algebraic over $\Dclass_r$ with minimal polynomial $g$. Since $\xi$ is a simple root, take a rational isolating interval on which $g$ is monotone and $|g'|\ge c$ for some rational $c>0$. At a midpoint $t$ evaluate $g(t)$ to error $\epsilon=c\,2^{-m-4}$ using coefficient precision $m+O(1)$. If the computed absolute value is at most $2\epsilon$, then $|t-\xi|\le3\epsilon/c$. Otherwise its sign determines the half containing $\xi$. After $O(m)$ bisections the interval has length at most $2^{-m-1}$. In either case round the midpoint to $m$ fractional bits. This gives the required approximation without testing equality of real coefficients.
\end{proof}

\begin{proposition}\label{prop:levels}
For $r\ge2$, we have $\lambda_r\in\Dclass_{r+1}\setminus\Dclass_r$.
\end{proposition}
\begin{proof}
If $\lambda_r\in\Dclass_r$, run its program at precision $m+2$, project the output onto $[0,1]$ and round to the nearest multiple of $2^{-m}$. This gives a table with error at most $2^{-m}$ in time $E_r(C'm)$ for all large $m$, contrary to the proof of Proposition~\ref{prop:exclude}.

Conversely, compute the digits with $a_j\le m+4$. The omitted tail is less than $4\cdot2^{-m-5}$, so rounding the partial sum suffices. There are $O(m)$ tests, each with $m_j\le m+8$, using only the first $O(\log(m+2))$ tables. Binary counting and universal simulation take time polynomial in $E_r((m+8)^2)$ and the table size. For fixed $r$ the time is therefore at most $E_r(c(m+8)^2)\le E_r(2^{C''m})=E_{r+1}(C''m)$ for suitable $c,C''$ and all large $m$.
\end{proof}

\begin{proof}[Proof of Theorem~\ref{thm:excluded}]
By Theorem~\ref{thm:time} and Lemma~\ref{lem:field}, $\Krad\subset\Dclass_2$, since the only finite radius outside $(0,1)$ is one. The fields $\Dclass_r$ are nested. Proposition~\ref{prop:levels} gives
\[
 \Dclass_2(\lambda_2,\ldots,\lambda_{r-1})\subseteq\Dclass_r,\qquad
 \lambda_r\notin\Dclass_r.
\]
By Lemma~\ref{lem:field}, $\lambda_r$ is transcendental over $\Dclass_r$. Induction gives algebraic independence over $\Dclass_2$. Proposition~\ref{prop:exclude} gives the remaining assertions.
\end{proof}

\subsection{A Cantor set of Liouville numbers}
Put $\Efield=\bigcup_{r\ge2}\Dclass_r$. This field contains $\Krad$ and every $\lambda_r$.

\begin{theorem}\label{thm:cantor}
Every nonempty open subinterval of $(0,1)$ contains a Cantor set of Liouville numbers algebraically independent over $\Efield$. Its points have the form
\[
 x=S_0+\sum_{j\ge1}c_j\,2^{-((j+2)!+h)},\quad c_j\in\{1,2\},
\]
with a common dyadic $S_0$ and integer $h\ge0$. Given a rational subinterval, one can construct the set effectively. Its computable points are dense.
\end{theorem}
\begin{proof}
First list computable reals uniformly so that every element of $\Efield$ occurs. Enumerate programs with time limits $E_r(Cm)$ for integers $r\ge2$ and $C\ge1$. Write $u_m$ for the signed dyadic output at precision $m$, taking zero for a missing or invalid output. Put $z_1=u_1$ and project $u_{m+1}$ onto the closed interval of radius $3\cdot2^{-m-1}$ about $z_m$ to obtain $z_{m+1}$. The limit lies within $3\cdot2^{-m}$ of $z_m$. If $|u_m-x|\le2^{-m}$ for all $m$, then $|u_{m+1}-u_m|\le3\cdot2^{-m-1}$, so $z_m=u_m$ for every $m$. For each $x\in\Efield$ we can prescribe the finitely many exceptional outputs and increase $C$. Thus $x$ occurs on the list.

Enumerate polynomials in finitely many variables with coefficients from this list, using one coefficient for each distinct monomial. Approximate their coefficients in parallel and list a polynomial as soon as some coefficient interval excludes zero. Every nonzero polynomial over $\Efield$ in a positive number of variables occurs.

Choose $S_0,h$ as in Proposition~\ref{prop:exclude}. A cylinder consists of all extensions of a fixed finite digit sequence. At stage $s$ split each retained cylinder by the next digit. For each of the first $s$ polynomials in the list, require nonvanishing on every ordered tuple of distinct children of the appropriate arity, after further restricting each child.

Assign one variable to each child and multiply the finitely many polynomials obtained by the indicated substitutions. Each factor is nonzero since the variables in each tuple are distinct. A nonzero polynomial cannot vanish on a product of infinite subsets of $\RR$, by induction on the number of variables. Each child is infinite by the separation of the digit intervals. Hence we can choose one point in each child satisfying all conditions simultaneously.

Nonvanishing persists on sufficiently small closed intervals about these points. Search in parallel over finite extensions of the children and coefficient precisions until rational interval arithmetic verifies all conditions. After $j$ digits use $4\cdot2^{-((j+3)!+h)}$ as a tail bound. The preceding argument gives termination at each stage.

The children are disjoint and their diameters tend to zero. Thus the path space of the binary tree maps homeomorphically onto a Cantor set. Any finite tuple of distinct paths eventually lies in distinct children, where each required polynomial is eventually tested. This proves algebraic independence. The denominator of a truncation divides $2^{(j+2)!+h}$, so the tail bound gives the Liouville inequalities. Paths with eventually constant binary choices give a dense set of computable points.
\end{proof}

\begin{remark}
The classical Liouville constant $\sum_{j\ge1}10^{-j!}$ lies in $\Dclass_2$ since truncation gives polynomial-time approximations. Does it belong to $\Radii$? Can one compute $\rho_X$ in time $2^{O_X(m)}$ for every fixed $X$ with $0<\rho_X<1$?
\end{remark}

\section*{Declaration of AI use}
The authors conceived the original ideas and interpreted all results. AI tools (Codex, ChatGPT, and Astra 6.3) were used to assist in the formulation of methods and proofs.

\bibliographystyle{plain}

\end{document}